\documentclass[11pt]{amsart}
\usepackage[T1]{fontenc}
\usepackage{lmodern}
\usepackage[margin=1in]{geometry}
\usepackage{amsmath,amssymb,mathtools}
\usepackage{booktabs,longtable,tabularx,array}
\usepackage{microtype}
\usepackage{xurl}
\usepackage[hidelinks]{hyperref}
\usepackage{enumitem}
\usepackage{fancyvrb}
\usepackage{graphicx}
\usepackage[section]{placeins}
\setlist{itemsep=3pt,topsep=5pt}
\newtheorem{theorem}{Theorem}[section]
\newtheorem{proposition}[theorem]{Proposition}
\newtheorem{lemma}[theorem]{Lemma}
\newtheorem{corollary}[theorem]{Corollary}
\theoremstyle{definition}

\theoremstyle{remark}

\newcommand{\lk}{\operatorname{lk}}

\newcommand{\Int}{\operatorname{int}}
\newcommand{\R}{\mathbb{R}}
\newcommand{\Z}{\mathbb{Z}}
\newcommand{\T}{\mathbb{T}}
\newcommand{\code}[1]{\texttt{#1}}
\newcommand{\hash}[1]{{\footnotesize\nolinkurl{#1}}}
\newcommand{\E}{E_{\mathrm{OAI}}}
\newcommand{\K}{K_{83}}
\newcommand{\W}{W_{83}}
\newcommand{\commit}{\nolinkurl{231fff3d84657fd4e36282e32c099d048bbe6b68}}

\title[The OpenAI Lean Exotic 4-sphere]{An 83-vertex triangulation of the\\OpenAI Lean Exotic 4-sphere}
\author{Vance Faber}
\author{Michael Murphy}
\date{15 December 2026}
\hypersetup{
  pdftitle={An 83-vertex triangulation of the OpenAI Lean Exotic 4-sphere},
  pdfauthor={Vance Faber and Michael Murphy},
  pdfsubject={Preprint, internal revision 6, 15 December 2026},
  pdfkeywords={four-manifolds, triangulations, PL topology, exotic spheres, computational certificates}
}

\begin{document}
\begin{abstract}
We construct an ordinary simplicial triangulation of the OpenAI Lean Exotic 4-sphere, the smooth four-manifold specified by the pinned Lean development of OpenAI, and provide a recorded PL simplification to 83 vertices and 3,372 four-simplices. The resulting f-vector is $(83,1929,6906,8430,3372)$. A common marked specification describes two products of pairs of pants, their six seam maps and two prescribed torus fillings. An explicit product chart for the exceptional neighborhood expresses both attachments by integral unimodular matrices. An ordinary mathematical comparison preserves the full attaching maps and normal framings, identifying the finite model with the particular filling in the formal theorem. Exact geometric assembly gives a source with 1,873,054 four-simplices. A quotient-face check and 275 move journals connect this source to the small triangulation. The journals contain 80,415,159 geometric moves and have a published successful end-to-end replay. Removing one specified four-simplex gives an 83-vertex compact exotic PL four-ball with 3,371 four-simplices, standard five-tetrahedron boundary, and exact reclosure. We also determine the integral homology of the common torus exterior from the final homology-sphere theorem. The new finite constructions and replay predicates are distinct from the imported analytic exoticness theorem. The data and verifiers are identified by hashes and versioned public releases.
\end{abstract}
\maketitle
\tableofcontents
\clearpage

\section{Introduction}
\label{sec:introduction}

A finite triangulation turns a specified smooth manifold into an object on which exact combinatorial computations can be performed. For this purpose, a small endpoint is useful only when its relationship to the intended construction is retained. Both the original geometric identification and the changes of triangulation must be accounted for.

This paper supplies those two comparisons for the manifold denoted \code{Surgery.filling} in the Lean development of OpenAI \cite{OAI}. We call this particular smooth manifold the \emph{OpenAI Lean Exotic 4-sphere} and write it as $\E$. The formal result used here is the theorem \code{filling\_has\_degree\_two\_and\_is\_exotic} at revision
\begin{center}\small\commit.\end{center}
It asserts exoticness for this particular filling. The definition of \code{ExoticFourSphere} includes a homeomorphism to the standard $S^4$ and the absence of a diffeomorphism to its standard smooth structure. We import this theorem; the finite computation below is not a new proof of its analytic argument.

\begin{figure}[!htbp]
\centering
\includegraphics[width=\textwidth]{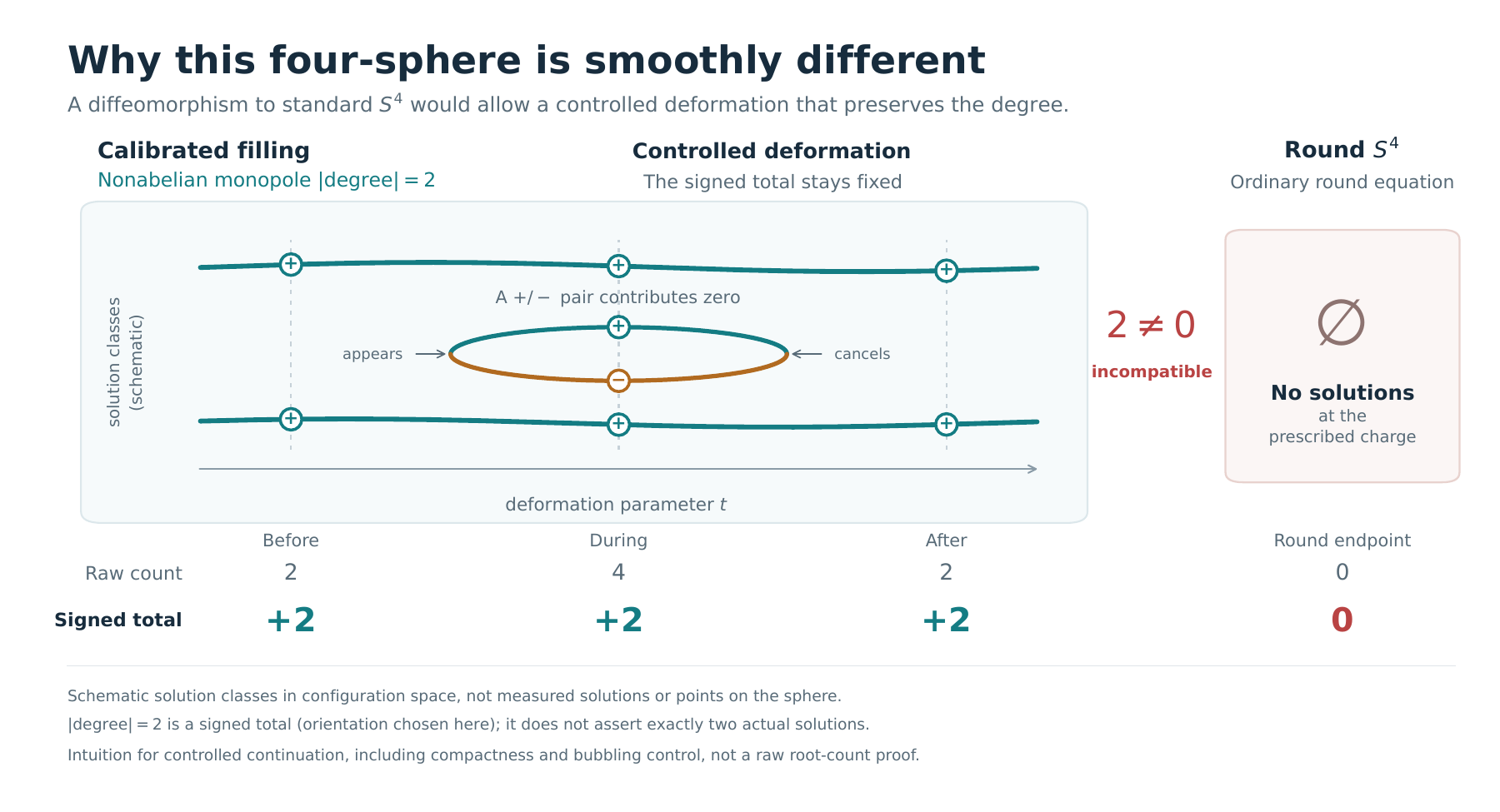}
\caption[Conceptual schematic of the imported degree obstruction]{Conceptual schematic of the obstruction imported from the pinned formal development~\cite{OAI}. The specified calibrated problem has absolute Fredholm degree~$2$. Under the hypothetical existence of a diffeomorphism to the standard four-sphere, the controlled continuation used in that proof would preserve the degree and reach an ordinary round problem with no solutions at the prescribed charge. The extra positive--negative pair illustrates cancellation in an oriented count; all three displayed signed totals are $+2$ after choosing an orientation. These curves are illustrative solution classes in configuration space, not computed monopole solutions or points on the manifold. The figure neither asserts exactly two actual solutions nor supplies an independent exoticness certificate.}
\label{fig:degree-obstruction}
\end{figure}

Figure~\ref{fig:degree-obstruction} explains the role of the imported obstruction. Its oriented count is attached to a specified calibrated equation and charge sector. A hypothetical diffeomorphism to the standard sphere would permit the controlled comparison in that proof with a round equation whose solution set is empty. The contradiction is global and depends on the analytic endpoint and continuation hypotheses. The drawn paths are schematic classes in configuration space; they are not geometric defects visible in a picture of the four-manifold.

The name distinguishes this pinned OpenAI construction from the separate Alp\"{o}ge--Claude construction developed at Anthropic \cite{AlpogeClaude}. Whether the two resulting manifolds are PL homeomorphic or diffeomorphic is not determined here.

The contribution is an explicit marked finite realization of that filling, an ordinary smooth/PL comparison, and a substantially smaller representative connected to the source by checked local operations. The construction records are supplied as Supplement A \cite{Construction}, and the simplification and puncture records are supplied in \cite{Dataset}. Their respective version DOIs are
\begin{center}\small
Supplement A: \url{https://doi.org/10.5281/zenodo.25213200}\\
Simplification and puncture: \url{https://doi.org/10.5281/zenodo.25209191}.
\end{center}

\begin{theorem}\label{thm:main}
There is a finite ordinary simplicial complex $\K$ with
\[
f(\K)=(83,1929,6906,8430,3372)
\]
whose realization is PL homeomorphic to the PL structure compatible with $\E$. In particular, $\K$ is a closed combinatorial four-manifold homeomorphic to $S^4$, but it is not PL homeomorphic to $\partial\Delta^5$.

The simplex with ordered vertices $(14,32,55,72,79)$ at index $97$ in the released array can be removed to give a complex $\W$ with
\[
f(\W)=(83,1929,6906,8430,3371),\qquad
f(\partial\W)=(5,10,10,5).
\]
Its realization is homeomorphic to $D^4$ and is not PL homeomorphic to the standard PL four-ball. The boundary is explicitly identified with $\partial\Delta^4$, and restoring the recorded simplex reconstructs the three triangulation arrays of $\K$ exactly.
\end{theorem}

The proof has three components. Sections~\ref{sec:finite} and \ref{sec:comparison} identify the finite marked construction with $\E$. Section~\ref{sec:certificate} proves the soundness of the certificate predicates and records the successful reduction to $\K$. Section~\ref{sec:puncture} proves the puncture conclusion. The passage from smooth exoticness to nonstandard PL type uses classical smoothing theory \cite{HirschMazur}, specifically uniqueness of the compatible smoothing of a fixed PL four-manifold as stated in \cite[Theorem~2]{Milnor}.

We use \emph{combinatorial manifold} in its usual local sense: vertex links are standard PL spheres or balls, as appropriate. We do not call $\K$ a combinatorial four-sphere, since that term conventionally means a complex PL homeomorphic to $\partial\Delta^5$. A \emph{compact exotic PL four-ball} here means a compact PL manifold homeomorphic to $D^4$ but not PL homeomorphic to its standard PL structure. Its boundary in this example is standard.

The common marked specification in Section~\ref{common:data} makes explicit the data shared by the coordinate models. The finite/Klein comparison supplies the proof used here. The complex-coordinate discussion in Section~\ref{common:complex} records checked local identities and states the additional marked-equivalence requirement for independently simplified complex formulas.

The counts in Theorem~\ref{thm:main} are explicit upper bounds. No minimality or priority assertion is made. The paper studies the closed realization and its specified puncture; locating a distinguished contractible submanifold or a boundary twist is not part of the argument.

\section{The formal target and the finite marked construction}
\label{sec:finite}

\subsection{The particular formal witness}
At the pinned revision, \code{OAI/Yamabe/ExoticSphere.lean} proves
\[
\begin{split}
&\operatorname{Nonempty}(\mathrm{DoubleFilling}(\mathrm{filling}))\;\wedge\\[-2pt]
&\qquad\mathrm{CountTransfer.Calibrated}(\mathrm{filling})
\;\wedge\;\mathrm{ExoticFourSphere}(\mathrm{filling}).
\end{split}
\]
The subsequent existential theorem uses this same witness. The geometric data in \code{DoubleFilling} specify two disjoint old torus neighborhoods, an exterior identification, new tube charts, and the complete overlap formulas; \code{doubleFilling\_of\_surgery} supplies these data for $\E$.

The exterior marking is a set equivalence with the specified local smoothness away from the old core tori. The new tube charts supply the filled-core comparison. We do not regard the marking itself as a global diffeomorphism between the old and filled manifolds. The official scope statement distinguishes the formal proof from the accompanying prose papers \cite{OAI}; we use the pinned formal filling and its theorem throughout.

\subsection{Products of pairs of pants and the corner circuits}
Let $P$ be the marked pair of pants built from two rational central hexagons, doubled along three alternating edges and provided with three cuff annuli. Its chosen triangulation has 41 vertices, 114 edges and 72 triangles. The two four-dimensional blocks are
\[
A=P_{012}\times P_{345},\qquad
B=P_{9\ell k}\times P_{867}.
\]
The subscripts label cuffs. Six seam maps identify the first-factor cuff faces with second-factor cuff faces. Their signed permutations, twists, shifts and integer angular jumps are retained from \code{BlockLabels.lean}; the exact tables are included in Supplement A. Their directed cuff labels are
\[
0\to3,\quad 1\to6,\quad 2\to7,\quad
9\to4,\quad \ell\to8,\quad k\to5.
\]
At zero seam momentum the source's seam formula gives the whole face map. This permits a rational piecewise-affine model of the face identifications. Integer angular wraps are kept as explicit translations in lifted coordinates.

The eighteen cuff-pair sectors form the five circuits in Table~\ref{tab:circuits}. Four are ordinary neighborhoods. The exceptional two-sector circuit has a half-turn in its normal coordinate and a half-translation in one circle factor.

\begin{table}[ht]
\centering\small
\caption{The normal corner circuits of the two-block model.}\label{tab:circuits}
\begin{tabular}{cll}\toprule
Fan & Ordered cuff-pair circuit & Type\\\midrule
0 & $(0,3),(1,3),(9,6),(0,4)$ & ordinary\\
1 & $(0,5),(2,3),(9,7),(1,4),(k,6)$ & ordinary\\
2 & $(1,5),(\ell,6),(k,8)$ & ordinary\\
3 & $(2,4),(\ell,7),(\ell,8),(9,8)$ & ordinary\\
4 & $(2,5),(k,7)$ & exceptional\\\bottomrule
\end{tabular}
\end{table}

The developed normal rays are checked in exact cyclic order. The ordinary fans cover the plane once with disjoint sector interiors. The two exceptional sectors cover a half-plane, and their negatives complete one developed disk. In coordinates $(z,c,f_{\rm raw})$ its closing action is
\begin{equation}\label{eq:deck}
(z,c,f_{\rm raw})\sim(-z,c,f_{\rm raw}+1/2).
\end{equation}
This action is free even at the disk center. The fan check establishes local degree one; an identity return matrix alone would not suffice to establish it.

\begin{figure}[!htbp]
\centering
\includegraphics[width=\textwidth]{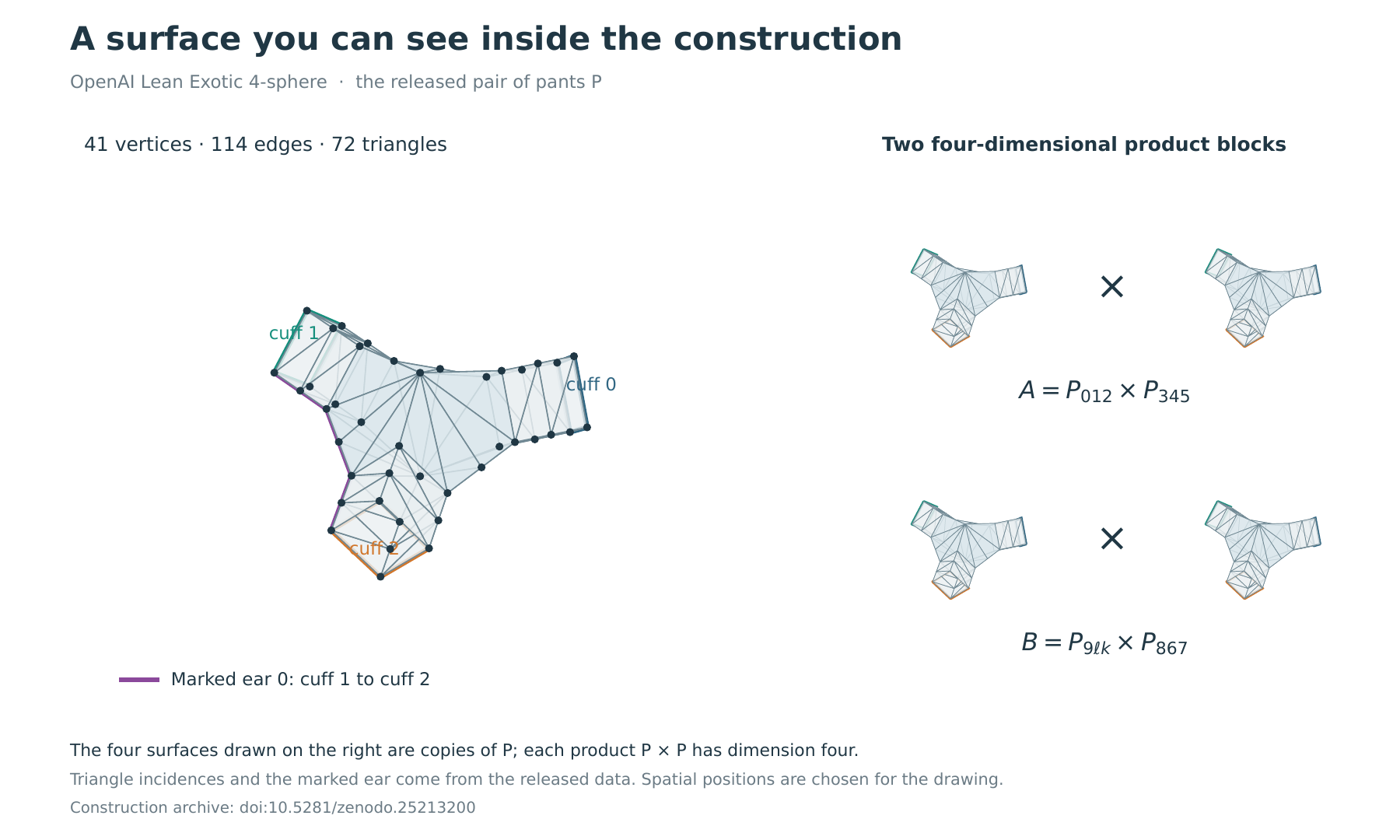}
\caption[The marked finite pair of pants and the two product blocks]{The marked pair of pants $P$ in the released finite construction, with its $41$ vertices, $114$ edges and $72$ triangles. The three cuffs are colored separately; purple marks ear~$0$ from cuff~$1$ to cuff~$2$. The four smaller surfaces represent the factors of $A=P_{012}\times P_{345}$ and $B=P_{9\ell k}\times P_{867}$, each a four-dimensional product. Incidences, cuff cycles and the marked ear are taken from the construction data~\cite{Construction}. Spatial positions are chosen for visibility and do not specify a metric on the assembled manifold. The seam identifications and torus fillings are described in the text.}
\label{fig:marked-pants}
\end{figure}

\subsection{The common marked construction}\label{common:data}

We separate the data specifying the manifold from the coordinates used to realize them. A marked pair of pants is an oriented compact genus-zero surface with three labelled boundary circles, parameterized cuff collars, and three parameterized connecting strips. Cutting along the connecting arcs gives front and rear hexagonal panels. Connecting arc \(j\) joins cuffs \(j+1\) and \(j-1\), with indices modulo three. The strips retain transverse coordinates and endpoint identifications, not just their core arcs. They will determine the arc-torus neighborhood.

Angles take values in \(\R/\Z\). The cuff origins are
\[
(m_0,m_1,m_2)=(0,1/4,-1/4).
\]
On the front and rear cuff segments, the marked angles associated with the panel parameter \(t\) are respectively \(t-m_j\) and \(1/2-t-m_j\). Extensions of the collars across their boundaries supply the germs needed for the four-dimensional corner charts. The Klein and finite hexagonal models below realize these markings; their strip comparison is given in Section~\ref{comparison-of-the-marked-pants-and-the-whole-ear-strip}.

The two blocks \(A=P_{012}\times P_{345}\) and \(B=P_{9\ell k}\times P_{867}\) use the displayed factor and cuff orders. For each directed seam \(e\) in Table~\ref{tab:seams}, write \(\pi_e,\sigma_e,D_{e,j},\delta_{e,j}\) for its transverse permutation, sign, winding and shift. Its full face identification, in source \(S^1\times P\) and target \(P\times S^1\) order, is
\begin{equation}\label{common:face-map}
F_e(a,z)=\bigl(h_e(z),-\sigma_e(a+\alpha_e(z))\bigr).
\end{equation}
Here \(h_e\) is the specified pants symmetry followed by collar rotations, and \(\alpha_e:P\to\R/\Z\) is the circle-valued shear. Only \(1\to6\) exchanges the panels. On a sufficiently thin marked cuff collar,
\[
h_e(\operatorname{cuff}_j(q,b))
 =\operatorname{cuff}_{\pi_e(j)}(q,\sigma_e b),
\qquad
\alpha_e(\operatorname{cuff}_j(q,b))=D_{e,j}b+\delta_{e,j}.
\]
The full maps, their corner germs and their relative extension classes belong to the specification. The integer table alone does not specify these maps.

Let \(M_0\) be the quotient of the two closed blocks by the equivalence relation generated by these face identifications. The reference realization is the pinned \code{blockManifold}: its theorem \code{blockMap\_eq\_iff} identifies equality of images of core points with this generated relation \cite{OAI}. Alternative coordinate formulas must be compared to that marked realization.

\subsection{Real lifts and relative interpolation}\label{common:lifts}

The real rotation at target cuff \(j\) is
\begin{equation}\label{common:rotation}
r_{e,j}=m_j-\sigma_e m_{\pi_e^{-1}(j)}-s_{e,j},
\end{equation}
where \(s_e=(-1/2,1/2,1/2)\) for \(1\to6\), and \(s_e=0\) otherwise. For the shear, put
\[
J_e=(-D_{e,2},0,D_{e,0}).
\]
The source prescribes rear-minus-front jump \(J_{e,j}\) along connecting edge \(j\). Its affine cuff lifts on the two panels are
\[
A^+_{e,j}(t)=D_{e,j}(t-m_j)+\delta_{e,j},\qquad
A^-_{e,j}(t)=D_{e,j}(1/2-t-m_j)+\delta_{e,j}+J_{e,j+1}.
\]
The identity \(J_{e,j-1}-J_{e,j+1}=D_{e,j}\) follows from \(\sum_jD_{e,j}=0\). These are the conventions of \code{Pants/CollarData.lean} and \code{Seam/RotationData.lean} \cite{OAI}.

\begin{table}[ht]
\centering\small
\caption{Relative shear jumps in source order and real rotations in target order. A full turn is retained as a real number.}\label{common:lift-table}
\begin{tabular}{cll}\toprule
Seam & \(J_e\) & \(r_e\)\\\midrule
\(0\to3\) & \((0,0,0)\) & \((1/4,1/4,-1/2)\)\\
\(1\to6\) & \((-1,0,0)\) & \((1/2,0,-1)\)\\
\(2\to7\) & \((0,0,0)\) & \((0,0,0)\)\\
\(9\to4\) & \((1,0,1)\) & \((-1/4,1/2,-1/4)\)\\
\(\ell\to8\) & \((1,0,0)\) & \((0,0,0)\)\\
\(k\to5\) & \((0,0,1)\) & \((1/4,1/4,-1/2)\)\\\bottomrule
\end{tabular}
\end{table}

Changing the final real cuff rotation by an integer, while retaining a profile that vanishes at the outer collar boundary, can change its relative isotopy class although the cuff-circle map is unchanged. Similarly, the cuff degrees do not record the relative class of a circle-valued shear. The panel jumps provide the additional data used here.

\begin{lemma}[Relative interpolation]\label{common:interpolation}
Let \(\alpha_0,\alpha_1:P\to\R/\Z\) be smooth shears whose real lifts on the cut panels have the same integer jumps and smooth matching across the cuts. Suppose the corresponding real lifts agree on a protected neighborhood \(U\) of the marked subsets. Then their difference descends to a smooth real function \(\beta:P\to\R\), zero on \(U\). For a fixed pants diffeomorphism \(h\) and sign \(\sigma\), the face maps
\[
F_v(a,z)=\bigl(h(z),-\sigma(a+\alpha_0(z)+v\beta(z))\bigr),
\qquad 0\leq v\leq1,
\]
form an isotopy from \(F_0\) to \(F_1\), stationary on \(S^1\times U\).
\end{lemma}

\begin{proof}
Subtracting the two panel lifts cancels their identical jumps, so the differences and their derivatives glue across every cut. Their prescribed equality on \(U\) gives \(\beta|_U=0\). Each \(F_v\) is invertible: from \((z',a')\), recover \(z=h^{-1}(z')\) and \(a=-\sigma a'-\alpha_0(z)-v\beta(z)\). This inverse depends smoothly on \(v\).
\end{proof}

For collar rotations one interpolates the real profiles: every intermediate map \((q,b)\mapsto(q,b+r_v(q))\) is invertible by subtraction. Agreement on the protected bands makes the interpolation stationary there. The piecewise-affine finite profiles admit the same topological argument and the relative smoothing used in Section~\ref{smooth-representatives-and-the-pl-category}.

These statements concern individual face maps. Their simultaneous use requires compatible behavior on intersecting collars and on the framed tube germs. Section~\ref{simultaneous-seam-comparison-and-negative-continuation} supplies the supported corrections, protected bands and negative continuation for this construction. No independent choice of six face isotopies is implicit.

\subsection{Corner charts and the filling markings}\label{common:corners}

With normal coordinates \(p,q\) and angular coordinates \(a,b\), the prescribed corner germ is
\[
((p,a),(q,b))\longmapsto
\bigl((q-Dp,\sigma b),(-p,-\sigma(a+Db)+\delta)\bigr).
\]
Thus its normal and angular matrices on column vectors are
\[
N_D=\begin{pmatrix}-D&1\\-1&0\end{pmatrix},
\qquad
T_{\sigma,D}=\begin{pmatrix}0&\sigma\\-\sigma&-\sigma D\end{pmatrix}
=\sigma N_D^{-T},
\]
with angular translation \((0,\delta)\). Both the developed sector domains and these affine transitions are retained. The five circuits are listed in Table~\ref{tab:circuits}; their complete fan check and exceptional free quotient are part of the local construction. An angular matrix omits the half-translation in Equation~\eqref{eq:deck}.

The marked filling data further specify the two disjoint parameterized torus neighborhoods, the based long and short circles, the meridian orientations, and the homotopy classes of the normal framings. The boundary attachments are the complete maps in Equations~\eqref{eq:arc-attachment} and \eqref{eq:corner-attachment}, including their longitude columns. A comparison must carry these data compatibly, up to the specified based collar isotopies. A positive normal determinant alone does not establish equality of framings; the explicit contraction in Section~\ref{framing-and-the-complete-arc-attachment} verifies zero winding on both core generators.

The successive objects are \(M_0\), its arc filling \(X(2,0,1)\), and the exceptional filling \(X(3,4,0)=\E\). Theorem~\ref{thm:realization} proves the required marked comparison for the finite and Klein realizations through both attachments. These names distinguish construction stages and make no additional standardness assertion about the intermediate stage.

\subsection{An optional complex-coordinate presentation}\label{common:complex}

A useful geometric picture of the pants is obtained by setting \(\omega=e^{2\pi i/3}\) and
\[
P_{\mathbb C}=\widehat{\mathbb C}\setminus
\bigcup_{j=0}^2\left\{z:\left|z-\tfrac43\omega^j\right|<\tfrac{\sqrt7}{3}\right\}.
\]
The three removed disks have disjoint closures. The fractional coordinate
\[
\xi_j(z)=\sqrt7\,\frac{z-\omega^j}{z+\omega^j}
\]
satisfies
\[
|\xi_j(z)|=1
\quad\Longleftrightarrow\quad
\left|z-\tfrac43\omega^j\right|^2=\tfrac79,
\]
by expanding \(7|z-\omega^j|^2=|z+\omega^j|^2\). Hence it parameterizes the \(j\)-th cuff. The marked expression
\(e^{2\pi i a_j}=-e^{-2\pi i m_j}\xi_j\) on that cuff gives the displayed front and rear angle formulas when \(\xi_j=-e^{2\pi it}\) and \(\xi_j=e^{-2\pi it}\), respectively.

These are exact coordinate identities. Using this presentation in place of the reference construction additionally requires a symmetry-compatible identification of the marked collars and strips, the relative interpolation data, and the framed surgery neighborhoods. Such a global marked equivalence for independently simplified complex formulas is not asserted here. The proof of Theorem~\ref{thm:main} uses the finite/Klein comparison; the complex presentation supplies a geometric illustration and a separately checkable coordinate model.

\subsection{The complete attaching maps}
There are two disjoint fillings by $D^2\times T^2$. For the arc torus, use normal coordinates $(p,u)$ and core angles $(t,h)$. The positive branches are $\mathrm{ear}_0\times\mathrm{cuff}_0$ in $A$ and $\mathrm{cuff}_0\times\mathrm{ear}_0$ in $B$; the latter uses $(p,t)=(-p_{\rm local},1/2-s)$. All angular coordinates are measured in turns. The meridian is oriented from negative $p$, through $u>0$, toward positive $p$.

In new boundary coordinates $(m,t,h)$ the finite arc attachment is
\begin{equation}\label{eq:arc-attachment}
(m,t,h)\longmapsto(m,t+m,h),\qquad
A_{\rm arc}=\begin{pmatrix}1&0&0\\1&1&0\\0&0&1\end{pmatrix}.
\end{equation}
Rows are coefficients in the old basis $(\mu,\lambda,\mathrm{short})$, and columns are the images of the new generators. Thus both longitude images, as well as the meridian $\mu+\lambda$, are prescribed.

At the exceptional torus the raw angles are $(\theta,c,f_{\rm raw})$. Use the old peripheral basis
\[
\tau=(1/2,0,-1/2),\qquad c=(0,1,0),\qquad f=(0,0,1).
\]
The old disk meridian is $2\tau+f$. For new cap coordinates $(m,A,b)$, the complete final map in this basis is
\begin{equation}\label{eq:corner-attachment}
\begin{pmatrix}T\\C\\H\end{pmatrix}
=\begin{pmatrix}3&1&0\\4&4&3\\0&-1&-1\end{pmatrix}
\begin{pmatrix}m\\A\\b\end{pmatrix},\qquad \det B_{\rm corner}=1.
\end{equation}
Here $\theta=T/2$ and $f_{\rm raw}=H-T/2$. In particular, the new meridian is $3\tau+4c$. Equation~\eqref{eq:corner-attachment} is obtained from \code{DoubleFilling.attach\_corner}, including both longitude columns. It is an integral map in the peripheral lattice, not a matrix in the raw angular coordinates.

\subsection{Product coordinates for the two replacements}\label{sec:product-attachments}
The exceptional neighborhood in Equation~\eqref{eq:deck} admits an
explicit product chart that also records its normal framing.

\begin{lemma}\label{lem:exceptional-product-chart}
Let all angular coordinates be measured in turns.  On
\[
 Q=\bigl(D^2\times(\R/\Z)_c\times(\R/\Z)_{f_{\rm raw}}\bigr)
       /\bigl((z,c,f_{\rm raw})\sim(-z,c,f_{\rm raw}+1/2)\bigr),
\]
the map
\[
 \Phi([z,c,f_{\rm raw}])
   =\bigl(ze^{2\pi i f_{\rm raw}},c,2f_{\rm raw}\bigr)
\]
is a smooth diffeomorphism to $D^2\times\T^2$.  It preserves radial
distance and carries the central torus to $\{0\}\times\T^2$.
\end{lemma}

\begin{proof}
Every component is invariant under the deck action.  Given
$(w,c,\beta)$, choose either half $f_{\rm raw}$ of $\beta$ and set
$z=we^{-2\pi i f_{\rm raw}}$.  The other half changes $z$ to $-z$,
so the resulting quotient class is independent of the choice.  Local
smooth choices of the half-angle give smooth inverse charts, including
at $w=0$.  Finally $|w|=|z|$.
\end{proof}

The constant normal frame in the $w$-disk pulls back to
$(e^{-2\pi i f_{\rm raw}},i e^{-2\pi i f_{\rm raw}})$ along the
covering core.  Both vectors change sign under $f_{\rm raw}\mapsto
f_{\rm raw}+1/2$, exactly as required by the derivative of the deck
action.  Thus this is a specified framing of the quotient neighborhood.

On its boundary write $z=r e^{2\pi i\theta}$ and use the product
angles $\alpha=\theta+f_{\rm raw}$ and $\beta=2f_{\rm raw}$.
In the peripheral basis $(\tau,c,f)$ already used above, the relations
$\theta=T/2$ and $f_{\rm raw}=H-T/2$ give
\begin{equation}\label{eq:exceptional-product-basis}
 \begin{pmatrix}\alpha\\c\\\beta\end{pmatrix}
 =R\begin{pmatrix}T\\C\\H\end{pmatrix},\qquad
 R=\begin{pmatrix}0&0&1\\0&1&0\\-1&0&2\end{pmatrix}
 \in\operatorname{SL}(3,\Z).
\end{equation}
In particular the old disk meridian $2\tau+f$ becomes the product
meridian $(1,0,0)$.  With $\psi=m$, the complete exceptional attachment
in Equation~\eqref{eq:corner-attachment} therefore becomes
\begin{equation}\label{eq:exceptional-product-attachment}
 \begin{pmatrix}\alpha\\c\\\beta\end{pmatrix}
 =RB_{\rm corner}\begin{pmatrix}\psi\\A\\b\end{pmatrix}
 =\begin{pmatrix}0&-1&-1\\4&4&3\\-3&-3&-2\end{pmatrix}
  \begin{pmatrix}\psi\\A\\b\end{pmatrix}.
\end{equation}
This matrix has determinant one.  Its columns give the replacement
meridian $(0,4,-3)$ and the two longitude images $(-1,4,-3)$ and
$(-1,3,-2)$, respectively.  The determinant is taken in the primitive
quotient lattice: the raw angular formula $\beta=2f_{\rm raw}$ by
itself describes a map from the twofold covering torus.

For the arc replacement, cyclically reorder both source and target
coordinates in Equation~\eqref{eq:arc-attachment} as
$(t,\vartheta,\varphi)=(t,h,m)$.  Then the same complete map is
\begin{equation}\label{eq:arc-product-attachment}
 (t,\vartheta,\varphi)\longmapsto
       (t+\varphi,\vartheta,\varphi),\qquad
 A_{\rm arc}^{\rm prod}=\begin{pmatrix}1&0&1\\0&1&0\\0&0&1\end{pmatrix},
\end{equation}
where $\varphi$ is the replacement meridian angle and $\det A_{\rm arc}^{\rm prod}=1$.  These identities
express the two prescribed replacements by $D^2\times T^2$ in product
coordinates, retaining the meridians and both longitude columns.
The global marked equivalence required for the optional complex pants
presentation in Section~\ref{common:complex} remains a separate
comparison of the pants, seams and framed tube embeddings.

\subsection{Exact finite assembly}
Both tubes are cut using rational diamond cross-sections of model radius $1/8000$. Exact clipping leaves 11,408 exterior four-cells. The two caps begin with 7,296 and 1,536 four-simplices, respectively, giving 20,240 four-cells before the final common triangulation. The portable cell presentation records 125,292 three-cells, 70,860 directed affine partnerships and 49,684 geometric points. These are presentation counts; they are not quotient face counts of the final triangulation.

The cap boundaries initially have 384 and 768 tetrahedra. Their images in the exterior are specified by 2,412 and 3,782 exact affine patches. Rational coverage checks are recorded separately on each parent boundary tetrahedron. The negative arc continuation includes the additional corner wedge described in Section~\ref{sec:comparison}.

The file \code{filled\_cell\_presentation.json.gz} stores rational vertices, halfspaces, polygon cycles, four-cell incidences, affine partner maps, markings and input hashes. A fresh-process audit of this portable representation checks inverse affine maps, matched polygon cycles, full-dimensional convex four-cells, and the support of every three-cell in its prescribed cofaces. Common face refinement then reconciles hanging vertices and polygon triangulations across all partners. The recorded reconciliation checks 184,429 paired faces with no unresolved mismatch.

Extensions of the prescribed boundary meshes into convex cells are accepted using exact determinants, volume sums, and oriented boundary cancellation. The exported source $Q$ has
\begin{equation}\label{eq:source-f}
f(Q)=(106723,1256690,3959550,4682635,1873054),\qquad\chi(Q)=2.
\end{equation}
Its facet pairing is closed, connected and orientable. The source archive contains the cell and face receipts connecting this array to the finite marked geometry. The source file in that archive and the input of the public replay release have the same independently checked SHA-256 digest, recorded in Appendix~\ref{app:hashes}.

\subsection{Local manifold verification}
The source validation constructs the induced three-dimensional vertex links directly from the facet-pairing arrays and uses Regina 7.4 sphere recognition \cite{Regina}. Every one of the 106,723 vertices has a positive final recognition record. Identical link pairings may reuse a result, with the input pairing identified by its digest. The total link size, counting occurrences over all vertices, is 9,365,270 tetrahedra.

The append-only record retains an initial pass with two resource-limited unknowns, followed by successful recognition of both. The final record has no unknown or failed link. Unknowns are never treated as negative recognition results or silently accepted. These checks establish the local PL-manifold condition; the global identification with $\E$ comes from the following marked comparison.

\section{The marked smooth/PL comparison}
\label{sec:comparison}

\begin{theorem}[Marked realization]\label{thm:realization}
The geometric source $Q$ of Section~\ref{sec:finite} is PL homeomorphic to the PL structure compatible with $\E$. This identification preserves the prescribed pair of framed torus neighborhoods and compares both complete boundary attachments before filling.
\end{theorem}

We prove the statement by constructing compatible smooth representatives of the finite model and comparing their marked gluing data with the pinned source. The detailed chart records in Supplement A retain the same coordinates as the following argument. For the panel calculation, put
\[
q_0(x,y)=x,\qquad q_1(x,y)=y,\qquad q_2(x,y)=-x-y,
\]
\[
\langle(x,y),(x,y)\rangle=\frac{x^2+y^2+(x+y)^2}{3}.
\]
This is the source Klein quadratic form. Its value is at most $2/3$ on the hexagon $|q_i|\leq1$. The finite cuff markings are $(0,1/4,-1/4)$, with annulus depths $0\leq d\leq R$ and $R=1/1000$. Appendix~\ref{app:seams} records the full seam data.

\subsection{Comparison of the marked pants and the whole ear strip}\label{comparison-of-the-marked-pants-and-the-whole-ear-strip}

Put

\[
C=4\operatorname{arsinh}(1/\sqrt2),\qquad
d_R=\frac{\operatorname{arsinh}(R/C)}{C}.
\]

Map positive edge \(i\), with parameter \(t\), to the source point \(\operatorname{fromCuff}_i(R,t)\). Map negative edge \(j\), with parameter \(s\), to \(\operatorname{fromSeam}_j(0,-(1-4d_R)s)\). The cuff-ear overlap identities identify their endpoints. These arcs bound the source hexagon trimmed at cuff depth \(R\).

For completeness, the radial extension is justified directly. On a ray through \(x\) in the source hexagon, the \(i\)-th cuff depth at \(rx\) is

\[
\frac{C(1-rq_i(x))}{\sqrt{1-r^2\langle x,x\rangle}}.
\]

Here \(\langle x,x\rangle\leq2/3\). If \(q_i(x)\leq2/3\), the depth is at least \(C/3>R\). Otherwise its derivative has the sign of \(r\langle x,x\rangle-q_i(x)\), which is negative on \([0,1]\). The negative-edge inequalities are linear. Hence the trimmed region is star-shaped and every ray meets its boundary once. Coning the prescribed boundary map gives an equivariant panel homeomorphism; on each annulus the comparison is the actual source cuff chart.

The surgery requires comparison of an entire framed ear strip. The finite strip has coordinates \((p,s)\), with \(|p|\leq r\), \(-1/4\leq s\leq1/4\), and \(r=1/8000\). Its endpoints are

\[
E(p,-1/4)=\operatorname{cuff}_1(0,1/2-p),\qquad
E(p,1/4)=\operatorname{cuff}_2(0,1/2+p).
\]

The finite \(p\) is an angular displacement, not the source momentum. We give an explicit comparison, initially on a smaller transverse strip if necessary. The cuff depth on the southern and northern legs is

\[
d(s)=16R(s+1/4)\quad(-1/4\leq s\leq-3/16),
\] \[
d(s)=16R(1/4-s)\quad(3/16\leq s\leq1/4).
\]

In source strip coordinates \((P,S)\), set

\[
P=\sqrt{d(s)^2+C^2}\sinh(Cp)
\]

and

\[
S=
\begin{cases}
-1/4+C^{-1}\operatorname{arsinh}(d(s)/\sqrt{P^2+C^2}),&\text{southern leg},\\
1/4-C^{-1}\operatorname{arsinh}(d(s)/\sqrt{P^2+C^2}),&\text{northern leg}.
\end{cases}
\]

The source identities for \texttt{gap} and \texttt{dev} give the specified depth and the exact angular displacement \(p\). On the central strip put

\[
P_R(p)=\sqrt{R^2+C^2}\sinh(Cp),\qquad
\delta_R(p)=C^{-1}\operatorname{arsinh}\frac{R}{\sqrt{P_R(p)^2+C^2}},
\]

\[
P=P_R(p),\qquad
S=\frac43\bigl(1-4\delta_R(p)\bigr)s,
\qquad |s|\leq3/16.
\]

The formulas agree at \(s=\pm3/16\). On the central strip,
\[
\det\frac{\partial(P,S)}{\partial(p,s)}
=\frac43 P_R'(p)\bigl(1-4\delta_R(p)\bigr)>0,
\]
since \(P_R'>0\) and \(0<\delta_R(p)\leq\delta_R(0)<R/C^2<1/4000\).
On a leg, put \(\varepsilon=1\) in the south and \(\varepsilon=-1\) in the north, and regard \(S\) as a function of \((P,d)\). Then \(d'(s)=16R\varepsilon\),
\[
P_p=C\sqrt{d^2+C^2}\cosh(Cp),\qquad
\left.\frac{\partial S}{\partial d}\right|_P
=\frac{\varepsilon}{C\sqrt{P^2+C^2+d^2}}.
\]
Factoring the coordinate change through \((P,d)\) cancels the cross-terms. Since \(P^2+C^2+d^2=(d^2+C^2)\cosh^2(Cp)\), it gives
\[
\det\frac{\partial(P,S)}{\partial(p,s)}
=P_p d'(s)\left.\frac{\partial S}{\partial d}\right|_P
=16R>0.
\]
This establishes positivity on all three pieces, with one-sided derivatives at their joins. The first coordinate \(P\) is odd in \(p\), and the second coordinate \(S\) is even in \(p\). Thus the formulas respect panel reflection and the endpoint mirror relation

\[
(p,s)\longmapsto(-p,2s_{\mathrm{tip}}-s).
\]

On the second branch use the source convention \((p,t)=(-p_{\mathrm{local}},1/2-s)\). Writing \(q(s)=S(0,s)\), the induced longitude lift on \([-1/4,3/4]\) is

\[
\lambda(t)=
\begin{cases}
q(t),&-1/4\leq t\leq1/4,\\
1/2-q(1/2-t),&1/4\leq t\leq3/4.
\end{cases}
\]

Extend it by \(\lambda(t+1)=\lambda(t)+1\). It is increasing and based, and

\[
\lambda_v(t)=(1-v)t+v\lambda(t),\qquad 0\leq v\leq1,
\]

is a based isotopy of the long circle. The central panel comparison can be adjusted to the displayed strip comparison, relative to the cuffs, by the isotopy of strip germs fixing the core and having positive transverse derivative. Extending its velocity field with a compactly supported cutoff realizes the adjustment on the surface. The three ear strips are disjoint, and averaging the field and cutoff over the finite pants symmetries makes the construction equivariant.

\subsection{Simultaneous seam comparison and negative continuation}\label{simultaneous-seam-comparison-and-negative-continuation}

After transporting to the finite pants, the source and finite shear lifts have the same cuff values and the same integral jumps. Their difference therefore descends to a global real function. Interpolate this function and the real rotation profiles. Each intermediate face map is a transverse pants homeomorphism followed by an invertible circle translation or reflection. The isotopy is fixed on the thin corner bands \(d\leq R/2\).

Let \(F_0\) be a source face map and \(F_v\) its deformation to the finite one. The quotient correction can be made on either side of a face. On the source side use \(k_v=F_v^{-1}F_0\); on the target side use \(k_v=F_vF_0^{-1}\). These formulas satisfy the required commuting squares. Extend them into a face collar by

\[
(a,x)\longmapsto(a,k_{v\eta(a)}(x)),
\]

where \(\eta=1\) near the face and vanishes outside the chosen collar. Its inverse uses the inverse map at the same parameter.

Write \(A_i\) and \(B_i\) for the seams leaving first-factor cuff \(i\) of the respective blocks. The side choices are essential. Correct seam \(A_0\) on its source first-cuff-0 side and seam \(B_0\) on its target A second-cuff-1 side. The former misses the A positive ear strip, which avoids cuff 0; the latter misses the A positive tube's second cuff, which is cuff 0. Both leave the B positive branch untouched. The remaining corrections meet a positive tube only in a protected band where the correction is the identity. After removing those bands the supports can be taken disjoint. The exceptional corner neighborhood is fixed throughout.

For the negative normal half, the source seam and its inverse preserve the normal depth with the stated sign. On a uniform sufficiently small germ around the compact core, let \(G^{\mathrm L}_u\) and \(G^{\mathrm P}_u\) be the source and finite continuations from the common positive face to a negative slice. Their difference is

\[
J_u=G^{\mathrm P}_u(G^{\mathrm L}_u)^{-1},\qquad J_0=\mathrm{id}.
\]

The source inverse-germ theorems and compactness give a common interval of permissible \(u\). This is a local germ argument; it does not assume a global formula for a Hamiltonian flow. Extend the slice isotopy by its velocity field and a spatial cutoff supported in a slightly larger compact interior set. A second cutoff in the normal coordinate gives the actual collar map

\[
(u,x)\longmapsto(u,J_{\chi(u)u}(x)),\qquad u\leq0,
\]

where \(\chi=1\) near zero and vanishes at the outer collar. This is invertible slice by slice, agrees with the required comparison near the core, and is the identity at the outer collar.

There is one additional sector that must be included. At the cuff-2 end of the B branch, let \(q\geq0\) be the ear's cuff depth, \(h\) the short-circle angle, and \(\theta\) the variable cuff-2 angle, with angles measured modulo one. On the northern B leg,
\[
\theta=1/2+p_{\mathrm{local}}=1/2-p\pmod1.
\]
We retain this angle throughout both seam crossings. Each crossing has \(\sigma=1\), \(D=-1\) and \(\delta=0\) in the source corner formula. For the signed depth \(u\leq0\), the first crossing gives

\[
B(0,2):(u,h,q,\theta)
\longmapsto A(1,1):(q+u,\theta,-u,\theta-h).
\]

For \(q+u<0\), continue across \(A_1\) to obtain

\[
B(2,1):(q,\theta-h,-q-u,-h).
\]

Both radial coordinates are now nonnegative. The two models have this same affine corner germ, so the collar comparison patches across the wedge wall. The endpoint route identities preserve all four named coordinates \((p,t,u,h)\). Global injectivity of the finite tube follows from invertibility within each chart and separation of the open image types by their cuff factors; their boundary intersections are exactly the specified seam and tip identifications. The tube meets only ordinary corner fans 0 and 1.

\subsection{Framing and the complete arc attachment}\label{framing-and-the-complete-arc-attachment}

The preceding strip map preserves the short angle \(h\) and normal depth \(u\). Along the core its normal derivative in the global \((p,u)\) frame is

\[
\begin{pmatrix}a(t)&0\\0&1\end{pmatrix},\qquad a(t)>0.
\]

Explicitly, \(a=C\sqrt{d(s)^2+C^2}\) on the legs, \(a=C\sqrt{R^2+C^2}\) centrally, and \(a=C^2\) at the tips. The B-branch reversal yields the same positive coefficient at the joins. It has no short-angle dependence. A relative depth-preserving smoothing can replace this derivative by

\[
\begin{pmatrix}a(t,h)&b(t,h)\\0&c(t,h)\end{pmatrix},
\qquad a,c>0.
\]

These matrices have the explicit contraction to the identity

\[
\begin{pmatrix}(1-v)a+v&(1-v)b\\0&(1-v)c+v\end{pmatrix}.
\]

Thus the normal-bundle comparison has zero winding on both generators of the core torus. Positivity of the determinant alone would not prove that assertion. Conjugation of the tubular germ by normal dilations reduces it to its normal derivative; the triangular contraction and the based longitude isotopy \(\lambda_v\) then give a framed tubular isotopy. Compactness permits a uniform small tube. Standard relative tubular-neighborhood and isotopy-extension theorems extend this comparison inside the chosen neighborhoods.

The finite tube has the diamond cut \(|p|+|u|=r\). Its meridian parameter \(m\) starts at \((-r,0)\), passes through \((0,r)\), then \((r,0)\), then \((0,-r)\). This is the source's positive convention. The finite attachment is the entire map

\[
F(m,t,h)=(m,t+m,h),\qquad
A_{\mathrm{arc}}=\begin{pmatrix}1&0&0\\1&1&0\\0&0&1\end{pmatrix}.
\]

Rows are old meridian, long, and short coordinates; columns are new generators. In particular the meridian maps to \(\mu+\lambda\), with both longitude maps also fixed.

The source has instead the actual circle translation \(F_W(m,t,h)=(m,t+W(m),h)\). On the upper meridian half the real lift has endpoint values 0 and 1, and on the lower half its circle value is zero. Choose the lower real lift to be 1. Then \(W(m)-m\) is a continuous periodic real function.

The longitude change must be transported before simplifying this translation. Let \(L(m,t,h)=(m,\lambda(t),h)\), which extends over the cap by acting on its long factor. In finite coordinates the source attachment is

\[
L^{-1}F_WL(m,t,h)
=\bigl(m,\lambda^{-1}(\lambda(t)+W(m)),h\bigr).
\]

Replacing \(\lambda\) by \(\lambda_v\), with \(v\) decreasing from 1 to 0, gives an isotopy to \(F_W\). Its inverse subtracts \(W(m)\) inside the same conjugation. The subsequent isotopy

\[
(m,t,h)\longmapsto
\bigl(m,t+(1-v)W(m)+vm,h\bigr)
\]

gives \(F\). All maps are well defined on all three circles and fix the whole torus \(m=0\). Extending these isotopies through attaching collars identifies the fillings by their complete marked boundary maps.

The source tube radius is selected by an existence theorem; no equality with \(1/8000\) is asserted. Restrict both tubes to a common framed germ and interpolate positive radial cutting functions. If the source winding depends on radius, use its actual restriction to each cut; its endpoint lifts remain 0 and 1. Equivalently, retain the radius-dependent translation throughout the intervening punctured collar. This argument requires no radial homogeneity of the source winding.

\subsection{The complete exceptional attachment}\label{the-complete-exceptional-attachment}

On the exceptional old boundary, measured in turns, use the peripheral lattice basis

\[
\tau=(1/2,0,-1/2),\qquad c=(0,1,0),\qquad f=(0,0,1)
\]

in raw coordinates \((\theta,c,f_{\mathrm{raw}})\). The old disk meridian is \(2\tau+f\). If \((m,A,b)\) are coordinates on the new cap boundary, the source formula gives

\[
2a=A+m,\qquad \theta=m+a,\qquad c=8a+3b,\qquad
f_{\mathrm{raw}}=-3a-b.
\]

Writing \((T,C,H)\) for coefficients in \((\tau,c,f)\), so that \(T=2\theta\) and \(H=f_{\mathrm{raw}}+\theta\), yields

\[
\begin{pmatrix}T\\C\\H\end{pmatrix}
=B\begin{pmatrix}m\\A\\b\end{pmatrix},\qquad
B=\begin{pmatrix}3&1&0\\4&4&3\\0&-1&-1\end{pmatrix},
\qquad\det B=1.
\]

This derivation retains both longitude columns. The new meridian is \(3\tau+4c\).

Reduce a lifted value \(T\) to \(t=T-n\in[0,1]\). The normalized raw coordinates are

\[
\theta=t/2,\qquad
f_{\mathrm{raw}}=H-t/2=H-T/2+n/2.
\]

The \(n/2\) term implements the exceptional deck transformation and must be retained before ordinary integer angular wrapping. The actual finite boundary location in cuff coordinates \((d_1,\theta_1,d_2,\theta_2)\) is

\[
\bigl(r(1-2t),C,2rt,H-t/2\bigr),\quad0\leq t\leq1/2,
\]

in block A's local sector \((2,2)\), and

\[
\bigl(2r(1-t),H-t/2,r(2t-1),-C\bigr),\quad1/2\leq t\leq1,
\]

in block B's local sector \((2,2)\). The depths are nonnegative and sum to \(r\). The \(A_2\) crossing identifies the formulas at \(t=1/2\); the final \(B_2\) crossing, including the half-translation, identifies \(t=1\) with \(t=0\). These are affine coefficient identities, not numerical samples of trigonometric functions.

To compare with the literal smooth normal argument, let \(g(t)\) be twice the argument in turns of the corresponding finite diamond point. It is an increasing period-one lift satisfying \(g(0)=0\), \(g(1/2)=1/2\), and \(g(1)=1\). In actual peripheral coordinates, the finite map reads

\[
(t,C,H)\longmapsto
\bigl(g(t),C,H+(g(t)-t)/2\bigr).
\]

The isotopy

\[
K_v(t,C,H)=
\left((1-v)t+vg(t),\ C,\ H+\frac{v(g(t)-t)}2\right)
\]

accounts for this change, including its fiber coordinate. Each intermediate angular lift is increasing; its inverse first inverts that lift and then subtracts the displayed fiber correction. The isotopy respects the deck relation and fixes both sector endpoints. Interpolating the positive radial function of the diamond with a small constant radius produces the required collar change. This correction is supported in the exceptional neighborhood, disjoint from the arc tube.

\subsection{Smooth representatives and the PL category}\label{smooth-representatives-and-the-pl-category}

The finite pair of pants already has its given PL structure. Its radial panel comparison is piecewise differentiable away from the central cone point. Inside a small central disk, disjoint from the marked collars and strips, replace the cone parametrization by an equivariant orientation-preserving disk parametrization linear near its center. Smooth the strip joins and scalar profiles relative to their fixed collar portions. Positive Jacobians and positive radial slopes persist under a sufficiently small such adjustment. These are surface and scalar-profile constructions.

Products of the resulting surface parametrizations give smooth representatives compatible with the finite block PL structures. The seam changes are smooth collar isotopies in these representatives. The source ambient seam germs and the collar representatives differ by a collar-germ adjustment fixed on the common face. Relative smoothing across that face preserves the boundary map and can be supported inside the specified collar. It respects the protected corners and the framed-tube comparison already established.

The exterior marking and the actual new cap charts now give smooth maps on the exterior and the two caps. Their overlap formulas are the maps compared in the two preceding subsections. The marking's bijectivity and the core chart formulas give coverage and injectivity for the glued map. Therefore the smoothed finite construction is diffeomorphic to \(\E\).

The classical ingredients are isotopy extension with controlled support, uniqueness of tubular neighborhoods retaining the induced bundle isomorphism, and relative smoothing across a collared hypersurface \cite[Chapter 4, Theorem 5.3; Chapter 8, Theorems 1.3, 1.4, 1.8 and 1.9]{Hirsch}. Uniqueness of the compatible piecewise differentiable triangulation class is supplied by Whitehead \cite[Theorem 8]{Whitehead}. Applying the last statement to the constructed smooth comparison gives the claimed PL homeomorphism. The explicit normal-bundle contraction is needed before applying the tubular-neighborhood theorem; that theorem does not erase a nontrivial framing automorphism.

\begin{proof}[Completion of the marked realization theorem]
The relative constructions above identify the two product blocks and the pair of framed tube germs. The full boundary isotopies, including their longitude and deck corrections, extend over attaching collars and compare the two fillings with the actual cap charts of $\E$. The finite construction with these compatible smooth representatives is therefore diffeomorphic to $\E$. Whitehead's compatible triangulation theorem identifies their PL structures.

Finally, the exact assembly and boundary-preservation checks in Section~\ref{sec:finite} identify the exported source array with a common subdivision of that finite construction. This is the finite assertion recorded by the completed realization release. Composing these identifications gives the claimed PL homeomorphism for the hash-bound source $Q$.
\end{proof}

\section{Ordinary simplicial realization and certified simplification}
\label{sec:certificate}

\subsection{The triangulation format}
An NPZ triangulation contains an ordered vertex-label array \code{simplices}, an adjacency array \code{adjacent}, and a gluing-permutation array \code{permutations}. A row corresponds to a four-simplex, also called a pentachoron. Facet $i$ is opposite local vertex $i$; a facet map is stored as a permutation of all five local vertices. At the geometric-source stage, simplex occurrences and their identifications specify the space.

An ordinary simplicial complex is generated by distinct five-element vertex sets and their downward closure. Passing from occurrences to this representation requires a quotient check. In particular, distinct quotient faces must not be merged merely because assigned vertex labels agree.

\begin{lemma}[Quotient-face criterion]\label{lem:quotient}
Let $Q$ be a finite facet-pairing quotient of four-simplices. Suppose that assigned vertex labels are distinct in each simplex, different top simplices have different label sets, and every facet gluing preserves labels. Suppose also that, for each $k=0,1,2,3$, quotient $k$-faces are in bijection with their $(k+1)$-element label sets. Then $Q$ is PL identified with the ordinary simplicial complex generated by the labelled top simplices.
\end{lemma}

\begin{proof}
Map each local simplex affinely to the simplex with the assigned labels. Compatibility with the facet maps gives a well-defined surjection from the quotient. If two points have the same image, their positive barycentric supports have the same labels. The proper-face bijections, or top-simplex uniqueness, identify their supporting local faces. Each such identification preserves the labels and hence the barycentric coordinates, so the original points were already identified. Conversely, every labelled simplex occurs. The identifications are affine on faces and respect their inclusions, giving the asserted PL identification. Distinct labels exclude a nontrivial self-identification inside a local face.
\end{proof}

Stage~0 retains the source adjacency and permutation arrays exactly. Its strict loader checks reciprocal facet maps, nondegenerate and unique top simplices, closedness, connectedness and the conditions of Lemma~\ref{lem:quotient}. Equivalence classes of local $k$-faces are computed from the facet maps. Labels are constant on these classes, and every observed label set occurs; equality of the class count and label-set count therefore proves bijectivity. The C++ replay loader uses a corresponding union-find check. Thus the ordinary simplicial source $K_0$ represents the actual pinned quotient $Q$.

\subsection{Local acceptance predicates}
Write $\mathcal F_K(\sigma)$ for the top-dimensional simplices of $K$ containing $\sigma$. Every geometric move lists its removed and inserted top facets. The checker rejects repeated vertices, duplicate listed facets, absent removals, and insertions duplicating unchanged facets. All these decisions use exact integers and finite sets.

For a bistellar move, let $A,B$ be disjoint nonempty vertex sets with $|A|+|B|=6$. The proposed replacement is
\begin{equation}\label{eq:bistellar}
A*\partial B\ \longrightarrow\ \partial A*B,
\end{equation}
where a vertex set also denotes its simplex. The old facets must be exactly $\mathcal F_K(A)$ and exactly the listed join $A*\partial B$; the simplex $B$ must be absent from $K$. Consequently $\lk_K(A)=\partial B$, including the empty-boundary case. This is the full local condition for the $1\leftrightarrow5$, $2\leftrightarrow4$ and $3\leftrightarrow3$ moves. The two local PL balls have the same boundary, so the replacement preserves PL type \cite[Definition~2.3]{Lickorish}.

For a contraction $u\mapsto v$, the edge $uv$ must exist. The checker requires the complete removed-vertex star and the exact nondegenerate images of its top simplices under the identification. It verifies the full link condition
\begin{equation}\label{eq:link-condition}
\lk_K(u)\cap\lk_K(v)=\lk_K(uv).
\end{equation}
In dimension four this includes vertices, edges, triangles and tetrahedra in the two vertex links. Since the edge link is two-dimensional, a common tetrahedron in the vertex links is forbidden. The empty face is automatic because $uv$ exists. Nevo's theorem applies to compact PL manifolds without boundary in arbitrary dimension and supplies preservation of PL-homeomorphism type under~\eqref{eq:link-condition} \cite[Theorem~1.4]{Nevo}. The contraction map itself need not be a homeomorphism.

A relabeling must be a bijection on exactly the used vertices. The verifier also supports snapshots and restores: a saved state is an already verified facet set, and a restore can only select such a state. The released compacted journals record the selected reduction path, while these general state-management predicates permit auditing uncompressed search histories as well.

\begin{proposition}[Soundness of the certificate predicates]\label{prop:replay}
Suppose the source $Q$ is a closed combinatorial four-manifold, Stage~0 satisfies Lemma~\ref{lem:quotient}, each journal record satisfies the predicates above, successive stages have identical endpoint and input data, and the final replayed facets equal those of $K$. Then $K$ is PL homeomorphic to $Q$. Every accepted branch state is PL homeomorphic to $Q$.
\end{proposition}

\begin{proof}
Lemma~\ref{lem:quotient} gives the initial identification. Induct on the records. Bistellar moves preserve PL type by their local model, contractions by~\eqref{eq:link-condition} and Nevo's theorem, and relabelings by simplicial isomorphism. A snapshot preserves this induction invariant, and a restore selects a state for which it already holds. Exact endpoint comparisons concatenate the conclusions across stages.
\end{proof}

The code enforces record ordering, a source-hash header, a terminal footer, and the absence of subsequent records. At an endpoint it strictly loads the supplied output and compares its canonical facet set with the replayed set exactly. It also checks the file digest and a digest of the canonical facets. The driver links successive files, compares the Stage~2 starting checkpoint with Stage~1b, and matches the final Stage~2 output with the closed file used by the puncture checker.

Proposition~\ref{prop:replay} is a mathematical statement about the predicates. It is accompanied by source inspection and executable replay, not a proof-assistant verification of the verifier, compiler or hardware. Hashes identify the data used by the computation; the local conditions and exact facet comparisons supply the mathematical content.

\subsection{The released reduction}
The manifest records Stage~0, two preliminary reductions, 273 compacted cycles, and the puncture verification: 277 stages altogether. There are 275 move journals. The first two reductions reach 5,713 and 1,874 vertices, respectively. Table~\ref{tab:milestones} records selected subsequent checkpoints. Every closed-stage face vector has Euler characteristic two and satisfies the four-manifold incidence identities.

\begin{table}[ht]
\centering\small
\caption{Selected authenticated closed checkpoints.}\label{tab:milestones}
\begin{tabular}{lrrrrr}\toprule
Checkpoint & $f_0$ & $f_1$ & $f_2$ & $f_3$ & $f_4$\\\midrule
Source / Stage 0 & 106,723 & 1,256,690 & 3,959,550 & 4,682,635 & 1,873,054\\
Stage 1 & 5,713 & 185,824 & 686,186 & 843,455 & 337,382\\
Stage 1b & 1,874 & 67,824 & 252,576 & 311,040 & 124,416\\
Cycle 1 & 976 & 34,894 & 129,836 & 159,860 & 63,944\\
Cycle 68 & 398 & 12,068 & 44,312 & 54,400 & 21,760\\
Cycle 118 & 181 & 4,306 & 15,434 & 18,845 & 7,538\\
Cycle 241 & 99 & 2,001 & 7,034 & 8,550 & 3,420\\
Cycle 261 & 94 & 1,955 & 6,900 & 8,395 & 3,358\\
Cycle 273 & 83 & 1,929 & 6,906 & 8,430 & 3,372\\
\bottomrule\end{tabular}\end{table}

The journals contain 80,415,984 records. Of these, 80,415,159 are geometric moves, 275 are relabelings, and 550 are headers or footers. Table~\ref{tab:moves} gives the geometric counts. The record totals are therefore not being used as a count of bistellar moves alone.

\begin{table}[ht]
\centering\small
\caption{Geometric moves in the 275 released journals.}\label{tab:moves}
\begin{tabular}{lr}\toprule
Operation & Count\\\midrule
$1\to5$ & 3,125\\
$2\to4$ & 53,264\\
$3\to3$ & 80,077,860\\
$4\to2$ & 171,145\\
$5\to1$ & 3,099\\
Edge contraction & 106,666\\
\midrule Total geometric moves & 80,415,159\\\bottomrule\end{tabular}\end{table}

The final closed file has
\[
f(\K)=(83,1929,6906,8430,3372).
\]
The published manifest reports successful replay of all stages. Its 276 adjacent hash handoffs agree, and its endpoint digests match the downloaded core artifacts. The final 84-to-83-vertex cycle has an additional reported check by the pure-Python implementation of the same mathematical predicates. These records, Proposition~\ref{prop:replay}, and the source identification establish the closed part of Theorem~\ref{thm:main}.

The endpoint was selected for its vertex count. For example, an earlier 94-vertex checkpoint has 3,358 pentachora, fewer than the final 3,372. The final vertex and simplex counts are thus concrete attained bounds for this certificate, without a claim that either objective is globally minimized.

\begin{proof}[Closed assertions of Theorem~\ref{thm:main}]
The source is a closed combinatorial four-manifold by Section~\ref{sec:finite}. Theorem~\ref{thm:realization} identifies its compatible PL type with $\E$, and Proposition~\ref{prop:replay} carries that type to the released $\K$. Its face vector is computed on the actual endpoint. The imported theorem gives a homeomorphism $\E\cong S^4$. If $\K$ were PL homeomorphic to $\partial\Delta^5$, uniqueness of compatible smoothing in dimension four \cite[Theorem~2]{Milnor} would make $\E$ diffeomorphic to the standard smooth four-sphere, contradicting the imported exoticness conclusion. The puncture assertions are proved in the next section.
\end{proof}

\section{A marked puncture and a compact exotic four-ball}
\label{sec:puncture}

Let $\sigma$ be the four-simplex at zero-based index $97$ in the released closed array, with ordered vertices
\[
(14,32,55,72,79).
\]
Remove its interior while retaining all proper faces, and let $\W$ be the resulting simplicial complex. Since $\K$ is ordinary simplicial and is a closed combinatorial manifold, $\sigma$ is an embedded standard PL four-ball. Its five facets have distinct neighboring four-simplices. The complement is a compact PL manifold with boundary.

The certificate lists all five unmatched tetrahedra and their maps from the facets of the standard $\Delta^4$. It checks every boundary vertex identification, coverage of the entire boundary, and cancellation of the induced orientations along the ten boundary triangles. The boundary is therefore the specified standard $\partial\Delta^4$, rather than merely a three-manifold with the same face counts. Appendix~\ref{app:puncture} gives the full local parametrization.

\begin{figure}[!htbp]
\centering
\includegraphics[width=\textwidth]{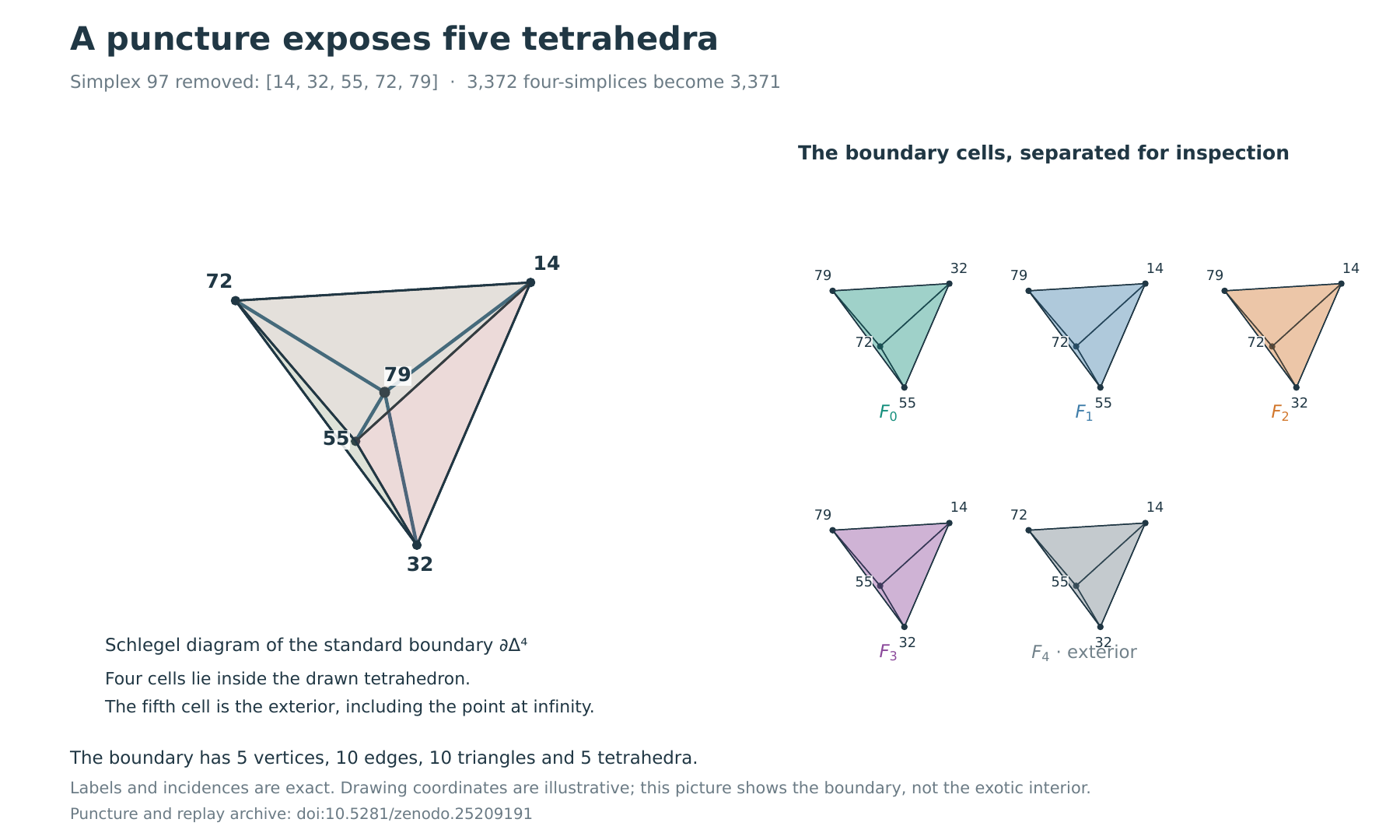}
\caption[The five tetrahedra exposed by the specified puncture]{The boundary exposed by deleting simplex~$97$, with ordered vertices $(14,32,55,72,79)$, from the released triangulation~\cite{Dataset}. At left, a Schlegel diagram of $\partial\Delta^4$ places vertex~$79$ inside the tetrahedron on the other four vertices. Four boundary cells are represented inside that tetrahedron; the fifth is represented by its exterior together with the point at infinity. At right, the five tetrahedra are separated and redrawn for legibility. Their vertex labels determine the exact face incidences. The boundary has $f$-vector $(5,10,10,5)$. The drawing describes this standard boundary, not the four-dimensional interior of the punctured manifold.}
\label{fig:puncture-boundary}
\end{figure}

Reinserting $\sigma$ at its original array index, lifting the other indices, and restoring the five recorded facet maps and their inverses recovers the original \code{simplices}, \code{adjacent} and \code{permutations} arrays exactly. The punctured face vector is
\[
f(\W)=(83,1929,6906,8430,3371).
\]
All proper faces of the removed simplex remain in its neighbors, so only the final entry changes. This also gives $\chi(\W)=1$ directly.

\begin{proposition}\label{prop:ball}
The realization of $\W$ is a compact exotic PL four-ball with standard boundary.
\end{proposition}

\begin{proof}
The preceding certificate identifies $|\W|$ with $|\K|\setminus\Int|\sigma|$ and identifies its boundary with $\partial\Delta^4$. This boundary has a bicollar in $|\K|$, from the collar of the complementary PL manifold and the collar in $\sigma$. Transport it by the established homeomorphism $|\K|\to S^4$. Brown's generalized Schoenflies theorem identifies the closures of the complementary components with topological four-balls \cite[Theorem~5]{Brown}. Hence $|\W|\cong D^4$ topologically.

If $\W$ were PL homeomorphic to a standard four-ball, its boundary gluing to $\sigma$ would yield the union of two standard PL balls. Any PL homeomorphism between their boundary spheres extends over a ball by coning after subdivision. That union is consequently PL homeomorphic to $\partial\Delta^5$. This contradicts the nonstandard PL type of $\K$. The boundary and reclosure statements were verified above.
\end{proof}

The compatible smoothing of this PL four-ball is nonstandard as well: a diffeomorphism to a standard smooth four-ball would induce a PL equivalence. This deduction uses the identified closed manifold, not a fundamental-group search on the complement. No smooth embedding of $\W$ into the standard $S^4$ is supplied by this argument.

\section{Consequences for finite simplification}
\label{sec:consequences}

The following consequences use the nonstandard PL type, so they apply to every triangulation in the same PL class, including every subdivision. They do not depend on the behavior of a particular search procedure.

\begin{corollary}\label{cor:pachner}
No finite sequence of bistellar moves and simplicial isomorphisms connects $\K$ to $\partial\Delta^5$. The same holds for any subdivision of $\K$.
\end{corollary}
\begin{proof}
Every such move preserves PL type. A subdivision also preserves PL type. The asserted connection would contradict Theorem~\ref{thm:main}. Pachner's theorem identifies bistellar equivalence with PL equivalence for closed combinatorial manifolds \cite[Theorem~5.9]{Lickorish}.
\end{proof}

\begin{corollary}\label{cor:morse}
No subdivision of $\K$ admits a discrete Morse function with critical vector $(1,0,0,0,1)$. No subdivision of $\W$ is collapsible.
\end{corollary}
\begin{proof}
A discrete Morse function with only one critical vertex and one critical top-dimensional cell on a PL manifold forces that manifold to be a standard PL sphere \cite[Theorem~5.1(3)]{Forman}. Also, a collapsible PL manifold is a standard PL ball, by the regular-neighborhood theorem recorded as \cite[Theorem~1.6]{Forman}. Either conclusion contradicts the established PL type.
\end{proof}

\begin{corollary}\label{cor:polytopal}
No subdivision of $\K$ is the boundary complex of a convex five-polytope. No subdivision of $\K$ is shellable, and no subdivision of $\W$ is shellable.
\end{corollary}
\begin{proof}
A convex polytope boundary has the standard PL sphere structure. A shellable triangulated manifold of sphere or ball type is a standard PL sphere or ball, respectively; the corresponding criterion is recorded in \cite[Corollary~I.3.10]{AB}. These conclusions again contradict Theorem~\ref{thm:main} and Proposition~\ref{prop:ball}.
\end{proof}

Thus the release supplies small, explicit inputs whose obstruction to these forms of simplification is mathematical. It does not determine a minimum number of vertices, a sharp discrete Morse vector, or an optimal number of handles. The recorded reduction remains useful because it places the specified nonstandard PL type in a much smaller finite representation while retaining its source comparison.

\subsection{The common exterior and filling meridians}
\label{sec:exterior-homology}

The two torus replacements retain a common exterior. Its integral homology
can be recovered from the final homology-sphere conclusion, while the
homology of earlier fillings depends on additional peripheral data.

\begin{proposition}\label{prop:exterior-homology}
Let \(X\) be a closed connected oriented four-manifold with the integral
homology of \(S^4\), and let \(N_1,N_2\subset X\) be disjoint marked
neighborhoods diffeomorphic to \(T^2\times D^2\). Put
\(E_{\mathrm{ext}}=X\setminus\operatorname{int}(N_1\cup N_2)\).
Then
\[
\bigl(H_0,H_1,H_2,H_3,H_4\bigr)(E_{\mathrm{ext}};\Z)
\cong (\Z,\Z^2,\Z^4,\Z,0).
\]
The images in \(H_1(E_{\mathrm{ext}};\Z)\) of the two oriented disk
meridians of these neighborhoods form an integral basis.
\end{proposition}

\begin{proof}
Excision with collar neighborhoods and the relative product calculation give
\[
H_k(X,E_{\mathrm{ext}};\Z)
\cong\bigoplus_{i=1}^2
H_k(T^2\times D^2,T^2\times S^1;\Z)
\cong H_{k-2}(T^2\sqcup T^2;\Z).
\]
Thus the relative groups in degrees \(4,3,2\) are respectively
\(\Z^2,\Z^4,\Z^2\), and the groups in degrees \(1,0\) vanish.
With the orientations induced from \(X\), its fundamental class maps to
\((1,1)\in H_4(X,E_{\mathrm{ext}};\Z)\). The long exact sequence of
the pair therefore gives
\[
H_4(E_{\mathrm{ext}})=0,\qquad
H_3(E_{\mathrm{ext}})\cong\Z^2/\langle(1,1)\rangle\cong\Z,
\]
\[
H_2(E_{\mathrm{ext}})\cong\Z^4,\qquad
H_1(E_{\mathrm{ext}})\cong\Z^2,\qquad
H_0(E_{\mathrm{ext}})\cong\Z.
\]
All groups here have integral coefficients. The isomorphism in degree one
is the boundary map
\(H_2(X,E_{\mathrm{ext}})\to H_1(E_{\mathrm{ext}})\).
Under excision, its two generators are the normal disks
\(\{p_i\}\times D^2\); their boundaries are the two stated meridians.
\end{proof}

Apply Proposition~\ref{prop:exterior-homology} to \(X=X_{340}=\E\) and
the two replacement-core neighborhoods. This uses the final filling's
integral homology as an input; it is not an independent recognition of
\(X_{340}\) or an identification of an alternative coordinate model.

More generally, filling a connected exterior with two copies of
\(T^2\times D^2\), with meridian images \(\nu_1,\nu_2\), gives
\begin{equation}\label{eq:homology-filling-quotient}
H_1(X_{\boldsymbol\nu};\Z)
\cong H_1(E_{\mathrm{ext}};\Z)
       /\langle[\nu_1],[\nu_2]\rangle.
\end{equation}
Indeed, the map from the two boundary components to the exterior and the
two caps is injective in degree zero. In the degree-one Mayer--Vietoris
cokernel, each cap's two longitude generators can be eliminated because
the boundary maps onto \(H_1(T^2\times D^2)\); its kernel is generated
by the meridian. Exactly the two displayed meridian relations remain.

Let \(e_1,e_2\) be the basis given by the final meridians, in arc and
exceptional order. Write the old meridian images as
\[
[\mu_1^{\mathrm{old}}]=ae_1+be_2,\qquad
[\mu_2^{\mathrm{old}}]=ce_1+de_2.
\]
Since \(X_{201}\) uses the new arc filling and the old exceptional
filling, Equation~\eqref{eq:homology-filling-quotient} gives
\begin{equation}\label{eq:intermediate-homology-matrix}
H_1(M_0;\Z)\cong
\operatorname{coker}\begin{pmatrix}a&c\\b&d\end{pmatrix},
\qquad
H_1(X_{201};\Z)\cong\Z/d\Z.
\end{equation}
Here \(\Z/0\Z=\Z\). Thus the intermediate first homology is cyclic.
Determining its order, or the group for \(M_0\), requires the marked
inclusion maps from both boundary three-tori into the exterior. The
attaching matrices specify which peripheral classes are killed, but do
not alone determine their images in \(H_1(E_{\mathrm{ext}};\Z)\).

\subsection{A matched reference filling as a subsequent comparison}\label{sec:matched-outlook}

A useful further finite construction would retain one triangulated common exterior for the reference filling \(X_{201}=X(2,0,1)\) and the exceptional filling \(X_{340}=X(3,4,0)\). It would record literally identical exterior simplices, compatible boundary triangulations, full peripheral markings, both filling maps, and an explicit correspondence of the exterior simplices. The initial matched pair should be retained before either side is simplified independently. Such a pair is not supplied by the present release.

The term \emph{reference filling} describes the role of \(X_{201}\) in the calibration and count-transfer construction. It does not assert that \(X_{201}\) is a standard sphere. The pinned theorem \code{ReferenceExists.exists\_reference} supplies calibration geometry and corner estimates; the topological recognition theorem used for \(\E\) concerns the final filling \cite{OAI}. No standardness proof for \(X_{201}\), and no Pachner reduction of a triangulation of it to \(\partial\Delta^5\), is used in this paper.

For orientation, the source's stratified Euler-characteristic calculation gives \(\chi(M_0)=2\); it accounts for the corner and seam strata rather than treating the closed block images as disjoint embedded pieces. Torus replacement preserves Euler characteristic because both \(D^2\times T^2\) and its boundary have Euler characteristic zero. Hence
\[
\chi(M_0)=\chi(X_{201})=\chi(X_{340})=2.
\]
For a closed connected oriented four-manifold in this sequence, rational Poincar\'e duality gives \(b_2=2b_1\). This rank identity does not determine integral torsion or a peripheral fundamental-group presentation. Full calculations for the intermediate stages remain a separate objective.

Equation~\eqref{eq:intermediate-homology-matrix} makes one prerequisite explicit: \(X_{201}\) can be an integral homology sphere only if \(d=\pm1\). Computing the marked peripheral images therefore precedes any proposed use of \(X_{201}\) as a standard-sphere control. The matched-pair construction itself does not require this hypothesis.

If a matched reference triangulation \(K_{201}\) is subsequently certified PL homeomorphic to \(\partial\Delta^5\), Corollary~\ref{cor:pachner} would exclude a finite Pachner path from it to a matched \(K_{340}\) identified with \(\E\). Failure to replay one particular sequence across the modified filling would not establish that conclusion. Nor does the exceptional corner's local deck action, already present in \(M_0\), by itself provide an exoticness certificate. A combinatorial invariant or an interface-transport obstruction is an additional research problem and is not needed for the results above. Tracing the topological sphere-recognition argument to a particular limiting construction or operation that cannot be performed in the PL category would require a further analysis; no such operation is identified here.

\section{Artifacts, reproducibility and verification scope}
\label{sec:reproducibility}

\subsection{Two complementary artifact packages}
The original realization package, distributed as Supplement A \cite{Construction} at version DOI \href{https://doi.org/10.5281/zenodo.25213200}{10.5281/zenodo.25213200}, contains the rational geometric presentation, the retained source files and their identities, the construction scripts, the detailed relative comparison documents, the final source mesh, and the geometry and vertex-link verification records. Its complete archive digest is given in Appendix~\ref{app:hashes}. The two key comparison documents are
\begin{center}\small
\path{corner/GLOBAL_COMPARISON_REVIEW.md}\\
\path{arc/FRAMED_COMPARISON_ADDENDUM.md}.
\end{center}
The completed \code{RELEASE\_SUMMARY.json} records the finite assembly and final manifold validation. The comparison document's earlier conditional assembly clause is discharged by those completed records. The construction source audit retains 49 copies representing 37 distinct Lean source files, checked by Git blob SHA-1 and content SHA-256 against the pinned revision.

The public simplification release \cite{Dataset} starts at that exact source mesh. Its core archive contains the source, Stage~0 and preliminary checkpoints, final closed and punctured triangulations, scripts, checksums and manifest. Its compressed journal archive contains the reduction records and intermediate Stage~2 checkpoints. Loose copies of the README, verification summary, checksum list, release manifest and puncture certificate permit immediate inspection. The core archive is 62,592,885 bytes; the journal archive is reported as approximately 1.23~GiB.

These packages document consecutive parts of the argument. The source-mesh digest binds them together. The original source construction and the new simplification should both accompany reproduction of the complete geometric claim.

\subsection{Replaying the released chain}
The reduction verifier requires Python 3.10 or later, NumPy, SciPy, zstd and a C++17 compiler. Starting in a fresh directory containing the published files, the full procedure is:
\begin{Verbatim}[fontsize=\small,frame=single,framesep=4pt]
shasum -a 256 -c SHA256SUMS.txt
tar -xzf lean_e_83v_core.tar.gz
zstd -dc lean_e_83v_journals.tar.zst | tar -xf -
cd zenodo_lean_e_83v
shasum -a 256 -c SHA256SUMS.txt
python3 scripts/verify_bundle.py --dual-check-final
\end{Verbatim}
The first checksum list authenticates the downloaded distribution; the second authenticates the core members. In the extraction pipeline, the final \code{-} tells tar to read standard input. The fresh directory also ensures that the C++ verifier is built from the supplied source. The journal hashes and checkpoint relationships are recorded in \code{release\_manifest.json}. The manuscript's ancillary files also supply these commands as \path{anc/replay_full.sh}.

For a smaller check, start in a fresh directory containing the core archive and run
\begin{Verbatim}[fontsize=\small,frame=single,framesep=4pt]
tar -xzf lean_e_83v_core.tar.gz
cd zenodo_lean_e_83v
shasum -a 256 -c SHA256SUMS.txt
python3 scripts/verify_bundle.py --core-only
\end{Verbatim}
These commands are also supplied as \path{anc/replay_core.sh}. This checks the pinned source, Stage~0 quotient isomorphism, final ordinary complex and puncture/reclosure. It does not replay the reduction from source to endpoint. The original construction archive has separate review, exact geometry rebuild, and complete vertex-link recognition commands in its README.

\subsection{What the recorded runs establish}
Our release includes a PASS record for a complete 277-stage replay, with a recorded total time of 1055.898 seconds, and a PASS record for a pure-Python replay of the final 84-to-83-vertex cycle in 2.989 seconds. In preparing this manuscript, we additionally downloaded the core files from the public record, checked all 13 internal core checksums, and reran the core-only verification. That execution returned PASS with a program-reported elapsed time of 42.74 seconds. This additional run checked the pinned source, Stage~0 quotient identification, final ordinary complex, and puncture/reclosure; it did not replay the reduction journals.

We also checked all 276 adjacent receipt handoffs and verified that the loose and archived copies of the manifest, README, and puncture certificate agree byte for byte. For the original construction archive, we checked the byte counts and SHA-256 digests of all 237 manifest entries and matched its source mesh to the replay input digest. These archive checks authenticate the supplied records; they do not constitute fresh executions of the geometric builders or vertex-link recognizers. The quoted timings describe the recorded executions and are not hardware-independent performance bounds.

The verifier driver checks mathematical continuity but does not itself assert every descriptive field of the release manifest, including the advertised stage or vertex counts. These counts and the release checksums are therefore checked separately. Its build helper can reuse a cached executable if the adjacent C++ source text matches; authoritative reproduction should use the fresh-directory procedure above.

\begin{table}[ht]
\centering\small
\caption{The logical roles of the principal evidence.}\label{tab:evidence}
\begin{tabularx}{\textwidth}{@{}p{0.28\textwidth}X@{}}\toprule
Component & Mathematical role\\\midrule
Pinned formal theorem & The particular smooth filling is homeomorphic, but not diffeomorphic, to standard $S^4$.\\
Marked comparison & An ordinary geometric argument identifies the finite construction with that smooth filling in the compatible PL category.\\
Exact finite assembly & Rational incidence, coverage and subdivision checks bind the geometric construction to the source arrays.\\
Source manifold records & Explicit induced links and sphere recognition establish the local combinatorial-manifold condition.\\
Move journals & Accepted local predicates and exact endpoint comparisons preserve the PL type to $\K$.\\
Puncture certificate & The specified simplex removal has the stated entire boundary and exact array reclosure.\\\bottomrule
\end{tabularx}
\end{table}

The implementation is an executable finite certificate system; the new mesh and its geometric comparison have not been formalized in Lean. We did not perform a fresh Lean build or a new audit of the imported analytic argument in preparing these artifacts. Table~\ref{tab:evidence} specifies where each mathematical conclusion enters, so that the formal theorem, ordinary proof, and executable checks can be assessed separately.

\subsection*{Use of computational assistance}
ChatGPT and Gemini assisted with the development and review of construction, simplification and verification code, packaging of the released artifacts, mathematical exposition, and preparation of this manuscript. The manuscript identifies the imported results, explicit arguments and finite checks on which its conclusions depend.

\appendix
\section{Exact seam data}
\label{app:seams}

Table~\ref{tab:seams} records the six seams from the source's integer data; the manuscript's ancillary files include the same entries in \path{anc/seams.csv}. Permutations, twists and shifts are in local cuff order $(0,1,2)$. Only the seam from cuff $1$ exchanges the front and rear panels. For a seam $e$, its zero-momentum face map is
\[
(a,z)\longmapsto
\bigl(\operatorname{rot}_e(\operatorname{iso}_e(z)),
-\sigma_e(a+\alpha_e(z))\bigr).
\]
The finite rotation with final cuff value $r_j$ is constant at $r_j$ for $0\leq d\leq R/2$, equals $2r_j(1-d/R)$ for $R/2\leq d\leq R$, and is zero on the central panel. Its real shear lifts have cuff values $D_i\theta+\delta_i$ and rear-edge jumps
\[
(J_0,J_1,J_2)=(-D_2,0,D_0).
\]
These jumps agree with the source, so differences of the finite and transported source lifts are globally real-valued. This is the relative interpolation used in Section~\ref{sec:comparison}.

\begin{table}[ht]
\centering\small
\renewcommand{\arraystretch}{1.2}
\caption{Exact seam data in local cuff order $(0,1,2)$.}\label{tab:seams}
\begin{tabular}{ccccccc}\toprule
Source & Target & Sign & Permutation & Twist $D$ & Shift & Final rotation\\\midrule
$0$ & $3$ & $-1$ & $(1,0,2)$ & $(0,0,0)$ & $(0,0,0)$ & $(1/4,1/4,-1/2)$\\
$1$ & $6$ & $+1$ & $(0,2,1)$ & $(0,-1,1)$ & $(0,0,0)$ & $(1/2,0,-1)$\\
$2$ & $7$ & $+1$ & $(0,1,2)$ & $(0,0,0)$ & $(0,0,0)$ & $(0,0,0)$\\
$9$ & $4$ & $+1$ & $(2,0,1)$ & $(1,0,-1)$ & $(0,0,0)$ & $(-1/4,1/2,-1/4)$\\
$\ell$ & $8$ & $-1$ & $(0,2,1)$ & $(0,1,-1)$ & $(0,0,0)$ & $(0,0,0)$\\
$k$ & $5$ & $-1$ & $(1,0,2)$ & $(1,-1,0)$ & $(0,0,1/2)$ & $(1/4,1/4,-1/2)$\\
\bottomrule\end{tabular}\end{table}

\section{Artifact identities}
\label{app:hashes}

The source archive and the simplification release contain the same geometric source file. SHA-256 digests identify the precise artifacts throughout this paper. The full source revision is \commit.

\begin{description}[style=nextline,leftmargin=0pt,labelindent=0pt,labelsep=0pt]
\item[Construction archive (Supplement A)]
\path{Lean_PL_realization_package.zip}, 139,692,506 bytes.\\
\hash{22dcfe5c804f0b5ba69f9e703be555b4db5f945eaab249c7b72185de37feeaf9}
\item[Portable geometric cell presentation]
\path{generated/filled_cell_presentation.json.gz}.\\
\hash{fa625c7ca6d69f16e66f5769e32dce8aab8e263b2a062edd68b53f96ac47daca}
\item[Pinned source]
\path{Lean_witness.tri.npz}.\\
\hash{e4b9713303c4af6474d3162804a5889a738ef888f64668d6008435fac697f89d}
\item[Stage 0 ordinary simplicial representation]
\path{stage0_simplicial.tri.npz}.\\
\hash{6c2eb752d1c2d03382376ca956bc64265d7d742629718b5e77f7b9a88f599928}
\item[Closed 83-vertex endpoint]
\path{data/stage3_final_83v/closed_83v.tri.npz}, also the final cycle checkpoint.\\
\hash{61fda4236a8046522f4ae27db75a9e582ac44488b8bf8b943e0ad6459db37844}
\item[Punctured endpoint]
\path{data/stage3_final_83v/exotic_4ball_punctured.tri.npz}.\\
\hash{49996b0e6bfd417dbba7a15ab1670fcde4436eea08b07668ed36373b1b77af5b}
\item[Core distribution]
\path{lean_e_83v_core.tar.gz}, 62,592,885 bytes.\\
\hash{563ff07e4549e9cdb3958d9718566173f46a21d8919239fcd0e8f153affc5f71}
\item[Journal distribution]
\path{lean_e_83v_journals.tar.zst}.\\
\hash{ff21f8384b1c0b74210c027dba6faeaf8e476e1e50a0ef1d16df8312f59a6f97}
\end{description}

We recomputed the construction-archive, core-archive and available payload digests during preparation of this manuscript. For the journal archive, we give the checksum published with the release; that archive was not downloaded during the additional core-only check. Canonical facet digests and all intermediate checkpoint and journal digests are recorded in the release manifest.

\section{The puncture parametrization}
\label{app:puncture}

Let the standard vertices of the removed simplex be ordered as $(0,1,2,3,4)$ and identified with $(14,32,55,72,79)$. For each omitted vertex $i$, Table~\ref{tab:puncture} gives the complementary simplex and its local facet, together with the five-index permutation from standard local coordinates. Its value at $i$ is the opposite local vertex of that facet. The other four values identify the boundary tetrahedron's vertices in standard order.

\begin{table}[ht]
\centering\small
\caption{Boundary parametrization after deleting simplex 97. Indices are zero-based.}\label{tab:puncture}
\begin{tabular}{crcl}\toprule
Standard facet & Complement simplex & Local facet & Local permutation\\\midrule
0 & 2699 & 2 & $(2,0,1,3,4)$\\
1 & 2692 & 1 & $(0,1,2,3,4)$\\
2 & 237 & 2 & $(0,1,2,3,4)$\\
3 & 3252 & 3 & $(0,1,2,3,4)$\\
4 & 2039 & 2 & $(0,1,3,4,2)$\\
\bottomrule\end{tabular}\end{table}

Every one of these is an unmatched facet of the punctured array, and there are no other unmatched facets. The table therefore specifies the entire boundary. Reclosure inserts the removed simplex at index $97$, shifts complementary indices at or above $97$ by one, and installs the listed permutations and their inverses. This reproduces all three closed triangulation arrays exactly.

\section{Source equations used in the comparison}
\label{app:source-map}

All paths below are relative to \code{lean/OAI/Yamabe/} at the pinned revision. Supplement A includes retained copies and their byte identities for the construction files and \path{ExoticSphere.lean}. The additional definition file \path{FourSphere.lean} is referenced directly at the pinned repository revision \cite{OAI}.

\begin{description}[style=nextline,leftmargin=0pt,labelindent=0pt,labelsep=0pt]
\item[Combinatorial seams and markings]
\path{Surgery/BlockLabels.lean}; \path{Surgery/Pants/SurfaceDefinitions.lean}; \path{Surgery/Pants/CollarData.lean}.
\item[Panel, cuff and ear coordinates]
\path{Surgery/Klein/BasicDefinitions.lean}; \path{Surgery/ArcTorus/TubeCoordinates.lean}; \path{Surgery/ArcTorus/TubeData.lean}.
\item[Face maps and inverse germs]
\path{Surgery/Seam/RotationData.lean}; \path{Surgery/Seam/Rotation.lean}; \path{Surgery/BlockPoint/SeamStepData.lean}; \path{Surgery/BlockPoint/SeamStep.lean}.
\item[Corner and arc continuation]
\path{Surgery/CornerCoordinates.lean}; \path{Surgery/CornerFans.lean}; \path{Surgery/ArcTorus/TubeGlue.lean}; \path{Surgery/ArcTorus/TubeParametrization.lean}.
\item[Full filling formulas]
\path{Surgery/ArcTorus/MeridianTwist.lean}; \path{Surgery/FillingMarking.lean}, especially \code{DoubleFilling.attach\_arc}, \code{DoubleFilling.attach\_corner}, and \code{doubleFilling\_of\_surgery}.
\item[Imported exoticness conclusion]
\path{ExoticSphere.lean}, theorem \code{filling\_has\_degree\_two\_and\_is\_exotic}; the predicate is defined in \path{FourSphere.lean}.
\end{description}


\begin{thebibliography}{99}

\bibitem{AB}
K.~A. Adiprasito and B. Benedetti,
\emph{Subdivisions, shellability, and collapsibility of products},
arXiv:1202.6606v3 (2013).
\url{https://arxiv.org/abs/1202.6606v3}.

\bibitem{Brown}
M. Brown,
\emph{A proof of the generalized Schoenflies theorem},
Bull. Amer. Math. Soc. \textbf{66} (1960), 74--76.
\href{https://doi.org/10.1090/S0002-9904-1960-10400-4}{doi:10.1090/S0002-9904-1960-10400-4}.

\bibitem{Regina}
B.~A. Burton, R. Budney, W. Pettersson, et al.,
\emph{Regina: Software for low-dimensional topology}, 1999--2025.
Version 7.4 was used for the recorded source-link recognitions.
\url{https://regina-normal.github.io/}.

\bibitem{Forman}
R. Forman,
\emph{Morse theory for cell complexes},
Adv. Math. \textbf{134} (1998), 90--145.
\href{https://doi.org/10.1006/aima.1997.1650}{doi:10.1006/aima.1997.1650}.

\bibitem{Hirsch}
M.~W. Hirsch,
\emph{Differential Topology}, Graduate Texts in Mathematics 33,
Springer-Verlag, New York, 1976.
\href{https://doi.org/10.1007/978-1-4684-9449-5}{doi:10.1007/978-1-4684-9449-5}.

\bibitem{HirschMazur}
M.~W. Hirsch and B. Mazur,
\emph{Smoothings of Piecewise Linear Manifolds},
Annals of Mathematics Studies 80,
Princeton University Press, Princeton, NJ, 1974.
\href{https://doi.org/10.1515/9781400881680}{doi:10.1515/9781400881680}.

\bibitem{Lickorish}
W.~B.~R. Lickorish,
\emph{Simplicial moves on complexes and manifolds},
Geometry \& Topology Monographs \textbf{2} (1999), 299--320.
\url{https://arxiv.org/abs/math/9911256}.

\bibitem{Milnor}
J. Milnor,
\emph{Differential topology forty-six years later},
Notices Amer. Math. Soc. \textbf{58} (2011), no.~6, 804--809.
\url{https://www.ams.org/notices/201106/rtx110600804p.pdf}.

\bibitem{Construction}
M. Murphy,
\emph{Finite PL realization of the pinned two-torus filling},
version~1, Zenodo, 14 December 2026.
\href{https://doi.org/10.5281/zenodo.25213200}{doi:10.5281/zenodo.25213200}.
Construction archive \path{Lean_PL_realization_package.zip}, Supplement A to this manuscript.
Archive and principal artifact SHA-256 digests are recorded in Appendix~\ref{app:hashes}.

\bibitem{Dataset}
M. Murphy,
\emph{Lean E: triangulation, puncture, and replay certificates},
version~1, Zenodo, 14 December 2026.
\href{https://doi.org/10.5281/zenodo.25209191}{doi:10.5281/zenodo.25209191}.

\bibitem{Nevo}
E. Nevo,
\emph{Higher minors and van Kampen's obstruction},
Math. Scand. \textbf{101} (2007), no.~2, 161--176.
\href{https://doi.org/10.7146/math.scand.a-15037}{doi:10.7146/math.scand.a-15037}.
Revised author version: \url{https://arxiv.org/abs/math/0602531v3}.

\bibitem{OAI}
OpenAI,
\emph{Formal Lean development of the exotic four-sphere},
\code{openai/math}, revision \commit, 4 December 2026.
Principal theorem: \code{OAI.Yamabe.filling\_has\_degree\_two\_and\_is\_exotic}.
\url{https://github.com/openai/math/tree/231fff3d84657fd4e36282e32c099d048bbe6b68/lean}.
Scope statement: \code{lean/docs/381.md}.

\bibitem{Whitehead}
J.~H.~C. Whitehead,
\emph{On $C^1$-complexes},
Ann. of Math. (2) \textbf{41} (1940), no.~4, 809--824.
\href{https://doi.org/10.2307/1968861}{doi:10.2307/1968861}.

\bibitem{AlpogeClaude}
L. Alp\"{o}ge,
\emph{ExoticFourSphere}, Lean code produced using Claude at Anthropic,
\code{manolesc/ExoticFourSphere}, revision
\nolinkurl{5845c7a2c1838138f1b73a862cb7225736977f77}, 7 December 2026.
\url{https://github.com/manolesc/ExoticFourSphere/tree/5845c7a2c1838138f1b73a862cb7225736977f77}.

\end{thebibliography}
\end{document}